\documentclass[11pt,a4paper]{article}

\usepackage[a4paper,margin=25mm]{geometry}
\usepackage{lmodern}
\usepackage{microtype}
\usepackage{amsmath,amssymb,amsthm,mathtools}
\usepackage{enumerate}
\usepackage{xcolor}
\usepackage{tikz}
\usepackage{float}
\usepackage[unicode,colorlinks=true,linkcolor=blue!50!black,citecolor=green!40!black,urlcolor=blue!50!black]{hyperref}

\newtheorem{theorem}{Theorem}[section]
\newtheorem{proposition}[theorem]{Proposition}
\newtheorem{lemma}[theorem]{Lemma}
\newtheorem{corollary}[theorem]{Corollary}
\newtheorem*{theoremA}{Theorem A}
\newtheorem*{theoremB}{Theorem B}
\newtheorem*{theoremC}{Theorem C}
\theoremstyle{definition}
\newtheorem{definition}[theorem]{Definition}
\newtheorem{example}[theorem]{Example}
\theoremstyle{remark}
\newtheorem{remark}[theorem]{Remark}
\newtheorem{question}[theorem]{Question}

\newcommand{\R}{\mathbb{R}}
\newcommand{\Z}{\mathbb{Z}}

\newcommand{\T}{\mathbb{T}}
\newcommand{\one}{\mathbf{1}}
\newcommand{\id}{\mathrm{id}}
\newcommand{\conv}{\operatorname{conv}}
\newcommand{\Fix}{\operatorname{Fix}}
\newcommand{\EA}{\mathrm{EA}}
\newcommand{\MAP}{\mathrm{MinAP}}

\title{Extreme amenability of abelian groups of bounded exponent and topological vector spaces}
\author{Gao Zhang}
\date{}

\begin{document}
\maketitle

\begin{abstract}
We prove that every minimally almost periodic Hausdorff abelian topological group of bounded exponent and every minimally almost periodic Hausdorff real topological vector space is extremely amenable. Our approach
is topological: we apply Dold's theorem to chessboard complexes to obtain a sufficient condition for
an element of an abelian topological group to act trivially on every minimal flow.
\end{abstract}

\medskip
{\small

}

\section{Introduction}\label{sec:intro}

Let $G$ be a Hausdorff abelian topological group, written additively. A \emph{$G$-flow} is a jointly continuous action of $G$ on a nonempty compact Hausdorff space. $G$ is \emph{extremely amenable} ($\EA$) if every $G$-flow has a fixed point, and \emph{minimally almost periodic} ($\MAP$) if every continuous homomorphism $G\to\T=\R/\Z$ is trivial. A nontrivial continuous character makes $G$ act on $\T$ by rotations without fixed points, so $\EA$ implies $\MAP$.

\begin{question}[Glasner {\cite{glasner}}, Pestov {\cite{pestov}}]\label{q:pestov}
Is every $\MAP$ Hausdorff abelian topological group extremely amenable?
\end{question}

The question is open even for monothetic groups, including monothetic Polish groups. For general background on extreme amenability we refer to Pestov's monograph \cite{pestov-book}.

Sabok \cite{sabok} proved that the group $L_0(\phi,A)$ of $A$-valued step functions with the topology of convergence in $\phi$ is $\EA$, where $\phi$ is a diffused submeasure and $A$ is a Hausdorff abelian topological group. The case where $\phi$ is a non-atomic probability measure and $A=\T$ is due to Glasner \cite{glasner}, who worked with all measurable functions. An abelian group is \emph{exotic} if it admits no nontrivial strongly continuous unitary representation. Herer and Christensen \cite{hc} proved that every exotic abelian group is $\EA$, and constructed the first examples of such groups. Further examples were later constructed by Banaszczyk \cite{banaszczyk} as quotients of Banach spaces by discrete subgroups.

\subsection{Main results}

We establish two main results answering Question~\ref{q:pestov} affirmatively for groups of bounded exponent and topological vector spaces.

\begin{theoremA}[Theorem~\ref{thm:bounded}]
For a Hausdorff abelian topological group $G$ of bounded exponent, the following are equivalent:
\begin{enumerate}[\textup{(}a\textup{)}]
  \item $G$ is $\EA$;
  \item $G$ is $\MAP$;
  \item $G$ has no proper open subgroup;
  \item every identity neighbourhood generates $G$.
\end{enumerate}
\end{theoremA}

A $G$-flow is \emph{minimal} if it has no proper nonempty closed $G$-invariant subset. The common minimal-flow kernel $W(G)$ is the set of elements acting trivially on every minimal $G$-flow; so $G$ is $\EA$ if and only if $W(G)=G$. The \emph{von Neumann kernel} $\mathbf{n}(G)$ is the intersection of the kernels of all continuous characters $G\to\T$. So $G$ is $\MAP$ if and only if $\mathbf{n}(G)=G$.

\begin{theoremB}[Theorem~\ref{thm:tvs}]
Let $E$ be a Hausdorff real topological vector space and $E'$ its continuous dual. Then $W(E)=\mathbf{n}(E)=\bigcap_{\ell\in E'}\ker\ell$. In particular, the following are equivalent:
\begin{enumerate}[\textup{(}a\textup{)}]
  \item $E$ is $\EA$;
  \item $E$ is $\MAP$;
  \item $E'=\{0\}$.
\end{enumerate}
\end{theoremB}

Farah and Solecki~\cite{fs} were the first to use algebraic topology to prove extreme amenability,
for $L_0$ groups with values in solvable compact groups. Sabok~\cite{sabok} built on their work,
using estimates of the chromatic numbers of certain graphs.

Our approach is also topological. Theorems~A and~B, as well as a new proof of Sabok's theorem
(Theorem~\ref{thm:sabok}), follow from the next theorem. Its proof applies Dold's theorem to
chessboard complexes, which we use to parametrize partitions of $[0,1]$ into finitely many parts, in
the spirit of Alon's necklace-splitting theorem~\cite{alon}.

\begin{theoremC}[Theorem~\ref{thm:discrete}]
Let $G$ be a Hausdorff abelian topological group and $h\in G$. Suppose that for every identity neighbourhood $U$ and every $R\ge1$ there exist a prime $q$, an integer $N\ge1$, and a decomposition $h=\sum_{i=1}^N v_i$ $(v_i\in G)$ such that
\begin{enumerate}[\textup{(}i\textup{)}]
  \item every sum of at most $4q^2R$ elements from $\{\pm v_1,\dots,\pm v_N\}$, repetitions allowed, lies in $U$;
  \item $q\sum_{i\in S}v_i\in U$ whenever $S\subseteq\{1,\dots,N\}$ is a union of at most $R$ intervals of consecutive integers with $\bigl||S|-N/q\bigr|\le R$.
\end{enumerate}
Then $h\in W(G)$.
\end{theoremC}

\subsection*{Organization}
Section~\ref{sec:prelim} collects basic facts about minimal flows, chessboard complexes, and Dold's theorem. Section~\ref{sec:criterion} proves Theorem~C and its path version. Section~\ref{sec:applications} applies these criteria to groups of bounded exponent, topological vector spaces, and groups of step functions $L_0(\phi,A)$.

\section{Preliminaries}\label{sec:prelim}
Throughout, all groups $G$ are Hausdorff abelian topological groups written additively with identity $0$.
\subsection*{Minimal flows}
Recall from the introduction that a $G$-flow is minimal if it has no proper nonempty closed $G$-invariant subset. Given a $G$-flow $Y$ and $h\in G$, we write $\Fix_Y(h)=\{y\in Y : h\cdot y=y\}$ for the fixed-point set of $h$. The \emph{common minimal-flow kernel} and the \emph{von Neumann kernel} of $G$ are given by
\[
  W(G) = \{h\in G : \Fix_Y(h)=Y \text{ for every minimal } G\text{-flow } Y\}
\]
and
\[
  \mathbf{n}(G) = \bigcap\{\ker\chi : \chi\colon G\to\T \text{ is a continuous homomorphism}\}.
\]

\begin{proposition}\label{prop:minimal}
Let $G$ be a Hausdorff abelian topological group.
\begin{enumerate}[\textup{(}a\textup{)}]
  \item Every $G$-flow contains a minimal subflow; consequently, $G$ is $\EA$ if and only if $W(G)=G$.
  \item $W(G)$ is a closed subgroup of $G$.
  \item If $Y$ is a minimal $G$-flow and $h\in G$ acts nontrivially on $Y$, then $\Fix_Y(h)=\emptyset$.
  \item $W(G)\subseteq \mathbf{n}(G)$.
\end{enumerate}
\end{proposition}

\begin{proof}
\textup{(a)} Consider the family of nonempty closed $G$-invariant subsets of a $G$-flow, ordered by reverse inclusion. By compactness, every chain in this family has nonempty intersection, which is again closed and $G$-invariant and thus provides an upper bound. By Zorn's lemma, this family has a maximal element, which is a minimal subflow. If $W(G)=G$, then every $G$-flow has a minimal subflow on which $G$ acts trivially, so every point of that subflow is fixed by $G$. Conversely, if $G$ is $\EA$, then every minimal $G$-flow contains a fixed point, whose singleton is a nonempty closed $G$-invariant subset and therefore equals the whole flow. Hence $W(G)=G$.

\textup{(b)} For each minimal $G$-flow $Y$, the kernel $\{h\in G : \Fix_Y(h)=Y\}=\bigcap_{y\in Y}\{h\in G : h\cdot y=y\}$ is an intersection of closed subgroups, hence a closed subgroup of $G$. Therefore, $W(G)=\bigcap_{Y\text{ minimal}}\{h\in G : \Fix_Y(h)=Y\}$ is a closed subgroup.

\textup{(c)} Since $G$ is abelian, for every $g\in G$ and $y\in\Fix_Y(h)$ we have $h\cdot(g\cdot y)=g\cdot(h\cdot y)=g\cdot y$, so $\Fix_Y(h)$ is $G$-invariant. It is closed because $Y$ is Hausdorff and $y\mapsto h\cdot y$ is continuous. As $h$ acts nontrivially on $Y$, $\Fix_Y(h)\neq Y$, and minimality of $Y$ implies $\Fix_Y(h)=\emptyset$.

\textup{(d)} If $h\notin \mathbf{n}(G)$, choose a continuous character $\chi\colon G\to\T$ with $\chi(h)\neq 0$. Let $G$ act on $\T$ by translations $x\cdot t=\chi(x)+t$, and pick a minimal subflow $Y\subseteq\T$ by~\textup{(a)}. Since $h\cdot t=\chi(h)+t\neq t$ for all $t\in\T$, $h$ acts nontrivially on $Y$, so $h\notin W(G)$.
\end{proof}

\subsection*{Chessboard complexes}

\begin{definition}\label{def:chessboard}
For integers $1\le m\le n$, the \emph{chessboard complex} \cite{chess} $\Delta_{m,n}$ is the finite abstract simplicial complex on the vertex set
\[
  V = \{1,\dots,m\}\times\{1,\dots,n\},
\]
the cells of an $m\times n$ grid, whose nonempty simplices are the nonempty subsets $\sigma\subseteq V$ containing at most one cell in each row and at most one cell in each column. That is, if $(r_1,c_1),(r_2,c_2)\in\sigma$ are distinct, then $r_1\neq r_2$ and $c_1\neq c_2$.

Let $\{\mathbf{e}_{r,c} : (r,c)\in V\}$ be the standard basis of $\R^V$. The \emph{geometric realization} $|\Delta_{m,n}|$ is the subspace of $\R^V$ consisting of all convex
combinations of the vertices of a nonempty simplex:
\[
  |\Delta_{m,n}| = \Bigl\{\sum_{(r,c)\in\sigma}\lambda_{r,c} \mathbf{e}_{r,c} \in \R^V : \emptyset\neq\sigma\in\Delta_{m,n},\ \lambda_{r,c}>0 \text{ for all } (r,c)\in\sigma,\ \sum_{(r,c)\in\sigma}\lambda_{r,c}=1\Bigr\}.
\]
Equivalently, each point $z\in|\Delta_{m,n}|$ has a unique \emph{carrier simplex} $\sigma_z=\{(r,c)\in V : z_{r,c}>0\}\in\Delta_{m,n}$ and is the convex combination $z=\sum_{(r,c)\in\sigma_z} z_{r,c} \mathbf{e}_{r,c}$ with positive coefficients.
\end{definition}

\begin{theorem}[\cite{chess}]\label{thm:chess}
For $1\le m\le n$, the chessboard complex $\Delta_{m,n}$ is \textup{(}$\min(m,\lfloor(m+n+1)/3\rfloor)-2$\textup{)}-connected. In particular, $\Delta_{m,2m-1}$ is \textup{(}$m-2$\textup{)}-connected.
\end{theorem}

\subsection*{Dold's theorem}

\begin{theorem}[\cite{dold}]\label{thm:dold}
Let $\Gamma$ be a nontrivial finite group and $n\ge 0$. If $X$ is an $n$-connected $\Gamma$-space and $Y$ is a free $\Gamma$-CW complex of dimension at most $n$, then there is no continuous $\Gamma$-equivariant map $X\to Y$.
\end{theorem}

We will use the following consequence of Theorem~\ref{thm:dold}.

\begin{lemma}\label{lem:coincidence}
Let $q$ be prime, $d\ge1$, and let $X$ be a \textup{(}$d(q-1)-1$\textup{)}-connected $\Z/q$-space. Fix a nonzero $T\in\Z/q$. Then for every continuous $\psi\colon X\to\R^d$ there is $z\in X$ with $\psi(z)=\psi(Tz)=\dots=\psi(T^{q-1}z)$.
\end{lemma}

\begin{proof}
Consider the $d(q-1)$-dimensional linear subspace
\[
  V = \Bigl\{(u_0,\dots,u_{q-1})\in(\R^d)^q : \sum_{j=0}^{q-1} u_j = 0\Bigr\}
\]
of $(\R^d)^q$, equipped with the $\Z/q$-action in which $T$ acts by the cyclic shift $\rho(u_0,u_1,\dots,u_{q-1})=(u_1,\dots,u_{q-1},u_0)$. Let $S(V)$ be its unit sphere with respect to the Euclidean norm on $(\R^d)^q$. The $\Z/q$-action on $S(V)$ is free. Indeed, suppose that there exist $s\in\{1,\dots,q-1\}$ and $u=(u_0,\dots,u_{q-1})\in S(V)$ such that
\[
  \rho^s(u) = (u_s,\dots,u_{q-1},u_0,\dots,u_{s-1}) = u.
\]
Then $u_j = u_{j+s}$ for all $j\in\Z/q$ (indices modulo $q$). Since $s$ generates $\Z/q$, we have $u_0=u_1=\dots=u_{q-1}$. Together with $\sum_{j=0}^{q-1} u_j = 0$, this gives $qu_0=0$, so $u=0$, contradicting $u\in S(V)$.

Suppose for contradiction that no $z\in X$ satisfies $\psi(z)=\psi(Tz)=\dots=\psi(T^{q-1}z)$. Define $\Phi\colon X\to V$ by
\[
  \Phi(z) = \Bigl(\psi(T^j z) - \frac{1}{q}\sum_{k=0}^{q-1}\psi(T^k z)\Bigr)_{j=0}^{q-1}.
\]
Since the values $\psi(T^j z)$ are not all equal, $\Phi(z)\neq 0$ for every $z\in X$, so $z\mapsto\Phi(z)/\|\Phi(z)\|$ is a well-defined continuous map $X\to S(V)$. Because $T^q=\id_X$, we have $\Phi(Tz)=\rho(\Phi(z))$, and since $\rho$ preserves the Euclidean norm, $z\mapsto\Phi(z)/\|\Phi(z)\|$ is $\Z/q$-equivariant. Since $X$ is $(d(q-1)-1)$-connected and $S(V)\cong S^{d(q-1)-1}$ admits the structure of a $(d(q-1)-1)$-dimensional free $\Z/q$-CW complex, this contradicts Theorem~\ref{thm:dold}.
\end{proof}

\section{The decomposition criterion}\label{sec:criterion}

In this section we prove the following theorem:
\begin{theorem}\label{thm:discrete}
Let $G$ be a Hausdorff abelian group and $h\in G$. Suppose that for every identity neighbourhood $U$ and every integer $R\ge1$ there exist a prime $q$, an integer $N\ge1$, and a decomposition $h=\sum_{i=1}^N v_i$ $(v_i\in G)$ satisfying:
\begin{enumerate}[\textup{(}i\textup{)}]
  \item  every sum of at most $4q^2R$ elements from $\{\pm v_1,\dots,\pm v_N\}$, repetitions allowed, lies in $U$;
  \item  $q\sum_{i\in S}v_i\in U$ whenever $S\subseteq\{1,\dots,N\}$ is a union of at most $R$ intervals of consecutive integers with $\bigl||S|-N/q\bigr|\le R$.
\end{enumerate}
Then $h\in W(G)$.
\end{theorem}
Assume the hypotheses of Theorem~\ref{thm:discrete}, and argue by contradiction. Suppose $h\notin W(G)$, so that $h$ acts nontrivially on some minimal $G$-flow $Y$. In what follows, we construct a chessboard complex $X$ equipped with a $\Z/q$-action and a continuous map $\psi$ from $X$ to a Euclidean space, and then apply Lemma~\ref{lem:coincidence} to find a point $z\in X$ on whose $\Z/q$-orbit $\psi$ is constant, which will lead to a contradiction.

\subsection*{Step 1: A separation map $f\colon G\to\R^r$}
\begin{lemma}\label{lem:sep}
Let $Y$ be a minimal $G$-flow on which $h$ acts nontrivially. Then there are an integer $r\ge1$, a continuous map $f\colon G\to\R^r$, a symmetric identity neighbourhood $U\subseteq G$, and $\eta>0$ such that for all $u\in U$ and $g\in G$,
\[
  \|f(h+u+g)-f(g)\|>\eta
  \qquad\text{and}\qquad
  \|f(u+g)-f(g)\|<\frac{\eta}{3}.
\]
\end{lemma}

\begin{proof}
By Proposition~\ref{prop:minimal}(c), $h$ has no fixed point in $Y$, so $h\cdot y\neq y$ for every $y\in Y$. Since $Y$ is normal, for each $y\in Y$ there is a continuous function $\varphi_y\colon Y\to[0,1]$ with $\varphi_y(y)=0$ and $\varphi_y(h\cdot y)=1$. The map $w\mapsto \varphi_y(h\cdot w)-\varphi_y(w)$ is continuous and equals $1$ at $w=y$, so
\[
  O_y = \bigl\{w\in Y : |\varphi_y(h\cdot w)-\varphi_y(w)| > \dfrac{1}{2}\bigr\}
\]
is an open neighbourhood of $y$ in $Y$. By compactness of $Y$, the open cover $\{O_y : y\in Y\}$ has a finite subcover $Y=\bigcup_{j=1}^r O_{y_j}$. Let $\Phi=(\varphi_{y_1},\dots,\varphi_{y_r})\colon Y\to\R^r$ and $\eta=1/4$. Then for every $y\in Y$, we have $y\in O_{y_{i}}$ for some $i$, so
\[
  \|\Phi(h\cdot y)-\Phi(y)\| \ge |\varphi_{y_i}(h\cdot y)-\varphi_{y_i}(y)| > \frac{1}{2} = 2\eta.
\]

Since the map $(u,w)\mapsto \|\Phi(u\cdot w)-\Phi(w)\|$ on $G\times Y$ is continuous and vanishes on $\{0\}\times Y$, compactness of $Y$ yields a symmetric open identity neighbourhood $U\subseteq G$ such that
\[
  \|\Phi(u\cdot w)-\Phi(w)\| < \frac{\eta}{3} \qquad (u\in U,\ w\in Y).
\]
Fix $y_0\in Y$ and define $f\colon G\to\R^r$ by $f(g)=\Phi(g\cdot y_0)$, which is continuous. For all $u\in U$ and $g\in G$, we have
\begin{align*}
   \|f(u+g)-f(g)\| &= \|\Phi((u+g)\cdot y_0)-\Phi(g\cdot y_0)\|\\
    &=\|\Phi(u\cdot(g\cdot y_0))-\Phi(g\cdot y_0)\| \\
    &< \frac{\eta}{3},
\end{align*}
and
\begin{align*}
  \|f(h+u+g)-f(g)\|
  &\geq \|f(h+g)-f(g)\|-\|f(u+h+g)-f(h+g)\|\\
  &> \|\Phi(h\cdot(g\cdot y_0))-\Phi(g\cdot y_0)\| - \frac{\eta}{3}\\
   &> 2\eta - \frac{\eta}{3} \\
   &> \eta.\qedhere
\end{align*}
\end{proof}

\subsection*{Step 2: A partition map $F\colon X\to G$}

Let $R=r+1$, where $r$ and $U$ are as in Lemma~\ref{lem:sep}. By the hypothesis of Theorem~\ref{thm:discrete}, there exist a prime $q$ and a decomposition $h=\sum_{i=1}^N v_i$ satisfying~\textup{(i)} and~\textup{(ii)} for $(U,R)$. Let $m=qR$, $K=\Delta_{m,2m-1}$, and $X=|K|$, with rows indexed by $\alpha=(k,\ell)\in\{0,\dots,q-1\}\times\{1,\dots,R\}$ and columns by $c\in\{1,\dots,2m-1\}$. For a simplex $\sigma\in K$, define $C(\sigma)=\{c:\exists\alpha,\,(\alpha,c)\in\sigma\}$, which is the set of columns meeting $\sigma$.

Given $z\in X$ with
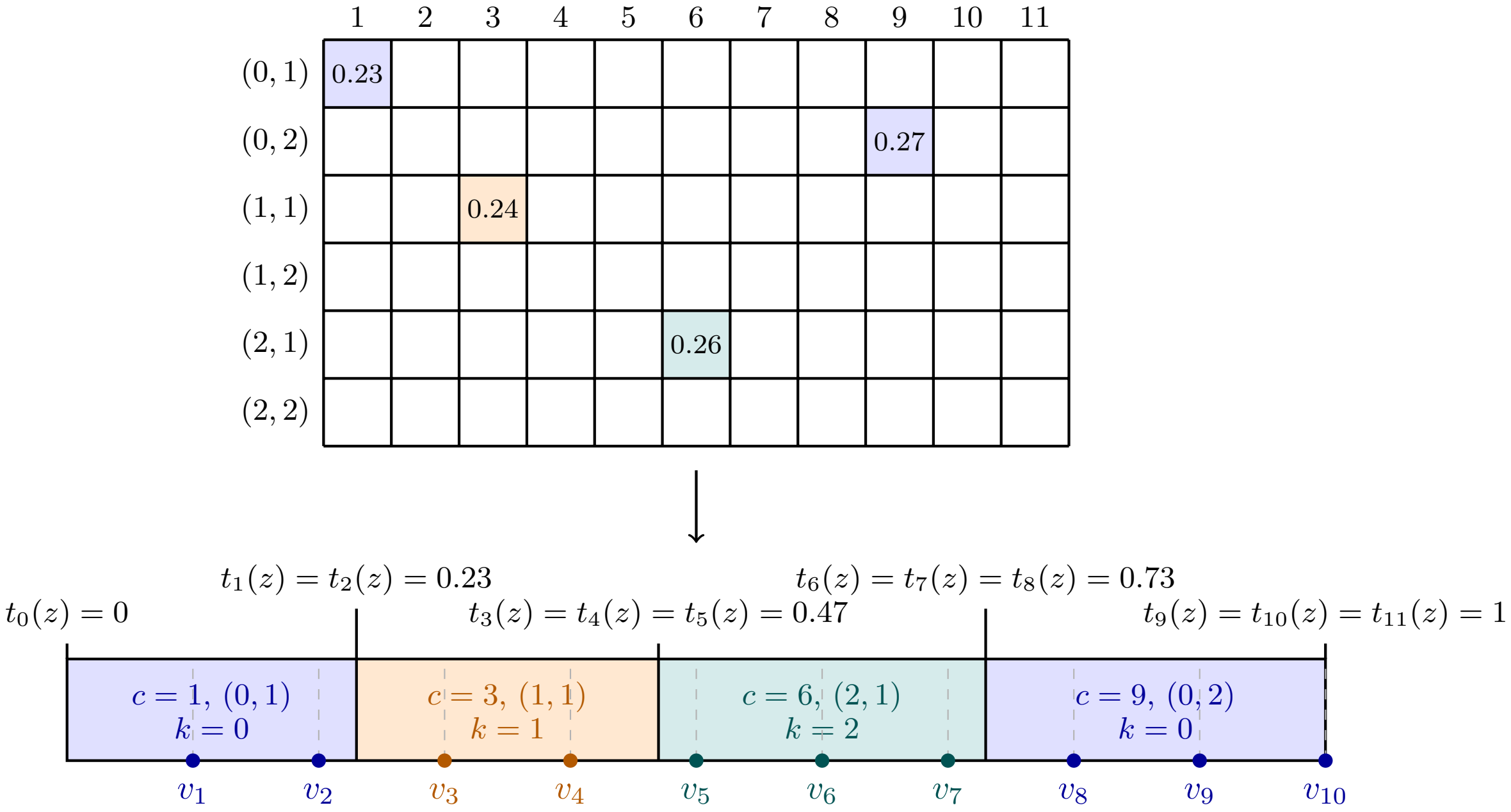
\[
  z=\sum_{(\alpha,c)\in\sigma_z} z_{\alpha,c}\,\mathbf{e}_{\alpha,c},
\]
let $z_{\alpha,c}=0$ for $(\alpha,c)\notin\sigma_z$. For each $c\in\{1,\dots,2m-1\}$, let $w_c(z)$ be the unique nonzero coordinate of $z$ in column $c$ if $c\in C(\sigma_z)$ and $0$ otherwise, and
\[
  t_c(z)=\sum_{j=1}^c w_j(z)
  \qquad\text{($t_0(z)=0$, so $0=t_0(z)\le t_1(z)\le\dots\le t_{2m-1}(z)=1$).}
\]
 The intervals $(t_{c-1}(z),t_c(z)]$ are empty for $c\notin C(\sigma_z)$, and the nonempty ones partition $(0,1]$. 

For each $k\in\{0,\dots,q-1\}$, there are at most $R$ pairs $(\ell,c)$ such that $((k,\ell),c)\in\sigma_z$. We define
\[
  S_k(z) = \bigcup_{(\ell,c):\,((k,\ell),c)\in\sigma_z} \{i\in\{1,\dots,N\} : t_{c-1}(z)< i/N \le t_c(z)\},
\]
which is a union of at most $R$ blocks of consecutive integers. Setting $x_k(z)=\sum_{i\in S_k(z)}v_i$, define
\[
  F(z) = \sum_{k=0}^{q-1} k\,x_k(z).
\]Figure~\ref{fig:partition-strip} shows an example.

\begin{figure}[tbp]
\centering
\begin{tikzpicture}[scale=1]
  \begin{scope}[shift={(2.65, 3.25)}, scale=0.7]
    \fill[blue!12]   (0,5) rectangle (1,6); 
    \fill[blue!12]   (8,4) rectangle (9,5); 
    \fill[orange!18] (2,3) rectangle (3,4); 
    \fill[teal!16]   (5,1) rectangle (6,2); 
    \draw[step=1cm,thick] (0,0) grid (11,6);
    \node[left] at (0,5.5) {\footnotesize $(0,1)$};
    \node[left] at (0,4.5) {\footnotesize $(0,2)$};
    \node[left] at (0,3.5) {\footnotesize $(1,1)$};
    \node[left] at (0,2.5) {\footnotesize $(1,2)$};
    \node[left] at (0,1.5) {\footnotesize $(2,1)$};
    \node[left] at (0,0.5) {\footnotesize $(2,2)$};
    \foreach \c in {1,...,11} {
      \node[above] at ({\c-0.5},6) {\footnotesize $\c$};
    }
    \node at (0.5,5.5) {\scriptsize $0.23$};
    \node at (8.5,4.5) {\scriptsize $0.27$};
    \node at (2.5,3.5) {\scriptsize $0.24$};
    \node at (5.5,1.5) {\scriptsize $0.26$};
  \end{scope}

  \draw[->,thick] (6.5, 3.0) -- (6.5, 2.25);

  \def\W{13.0}
  \def\H{1.05}

  \fill[blue!12]   (0,0) rectangle ({0.23*\W},\H);
  \fill[orange!18] ({0.23*\W},0) rectangle ({0.47*\W},\H);
  \fill[teal!16]   ({0.47*\W},0) rectangle ({0.73*\W},\H);
  \fill[blue!12]   ({0.73*\W},0) rectangle ({1.00*\W},\H);

  \draw[thick] (0,0) rectangle (\W,\H);
  \foreach \x in {0.23, 0.47, 0.73} {
    \draw[thick] ({\x*\W}, 0) -- ({\x*\W}, \H);
  }

  \draw[thick] (0, \H) -- (0, {\H+0.16}) node[above, font=\footnotesize] {$t_0(z)=0$};
  \draw[thick] ({0.23*\W}, \H) -- ({0.23*\W}, {\H+0.52}) node[above, font=\footnotesize] {$t_1(z)=t_2(z)=0.23$};
  \draw[thick] ({0.47*\W}, \H) -- ({0.47*\W}, {\H+0.16}) node[above, font=\footnotesize] {$t_3(z)=t_4(z)=t_5(z)=0.47$};
  \draw[thick] ({0.73*\W}, \H) -- ({0.73*\W}, {\H+0.52}) node[above, font=\footnotesize] {$t_6(z)=t_7(z)=t_8(z)=0.73$};
  \draw[thick] (\W, \H) -- (\W, {\H+0.16}) node[above, font=\footnotesize] {$t_9(z)=t_{10}(z)=t_{11}(z)=1$};

  \node[align=center, font=\footnotesize, blue!60!black]   at ({0.115*\W}, {\H/2}) {$c=1,\,(0,1)$\\[-1pt]$k=0$};
  \node[align=center, font=\footnotesize, orange!70!black] at ({0.35*\W}, {\H/2}) {$c=3,\,(1,1)$\\[-1pt]$k=1$};
  \node[align=center, font=\footnotesize, teal!65!black]   at ({0.60*\W}, {\H/2}) {$c=6,\,(2,1)$\\[-1pt]$k=2$};
  \node[align=center, font=\footnotesize, blue!60!black]   at ({0.865*\W}, {\H/2}) {$c=9,\,(0,2)$\\[-1pt]$k=0$};

  \foreach \i/\col in {1/blue!60!black, 2/blue!60!black, 3/orange!70!black, 4/orange!70!black, 5/teal!65!black, 6/teal!65!black, 7/teal!65!black, 8/blue!60!black, 9/blue!60!black, 10/blue!60!black} {
    \pgfmathsetmacro{\pos}{\i*0.1*\W}
    \draw[dashed, gray!60] (\pos, 0) -- (\pos, \H);
    \fill[\col] (\pos, 0) circle (2.1pt);
    \node[\col, font=\small, below=3pt] at (\pos, 0) {$v_{\i}$};
  }
\end{tikzpicture}
\[
  F(z) = 0\cdot (v_1+v_2)+1\cdot (v_3+v_4)+2\cdot (v_5+v_6+v_7)+0\cdot (v_8+v_9+v_{10}).
\]
\caption{Example for $q=3$, $R=2$, $N=10$ ($m=6$, $2m-1=11$) at $z = 0.23\,\mathbf{e}_{(0,1),1} + 0.24\,\mathbf{e}_{(1,1),3} + 0.26\,\mathbf{e}_{(2,1),6} + 0.27\,\mathbf{e}_{(0,2),9}$: the $6\times 11$ chessboard with the coefficients of $z$ (top) and the induced partition of $(0,1]$ (bottom), giving $S_0(z)=\{1,2,8,9,10\}$ (blue), $S_1(z)=\{3,4\}$ (orange), and $S_2(z)=\{5,6,7\}$ (teal).}
\label{fig:partition-strip}
\end{figure}

\begin{lemma}\label{lem:partition}
\begin{enumerate}[\textup{(}a\textup{)}]
  \item For every $c\in\{1,\dots,2m-1\}$, the function $t_c\colon X\to[0,1]$ is continuous.
  \item For every $k\in\{0,\dots,q-1\}$, the function $b_k\colon X\to[0,1]$, defined by \[
  b_k(z) = \sum_{(\ell,c):\,((k,\ell),c)\in\sigma_z} z_{(k,\ell),c},
\] is continuous and $\sum_{k=0}^{q-1}b_k(z)=1$ for all $z\in X$.
  \item For every $z\in X$ and $k\in\{0,\dots,q-1\}$, it holds that
  \[
    \bigl||S_k(z)|-Nb_k(z)\bigr|\le R.
  \]
\end{enumerate}
\end{lemma}

\begin{proof}
  \textup{(a), (b)} hold obviously.
  
\textup{(c)} For fixed $k$, there are at most $R$ pairs $(\ell,c)$ with $((k,\ell),c)\in\sigma_z$, and for each such pair, the difference between $Nz_{(k,\ell),c}$ and $|\{i\in\{1,\dots,N\} : t_{c-1}(z)< i/N \le t_c(z)\}|$ is at most $1$. Summing over these pairs gives the conclusion.\qedhere
\end{proof}

\subsection*{Step 3: Interpolation to a continuous map $\psi_f^{(n)}\colon X\to\R^r$}

With $f\colon G\to\R^r$ from Step~1 and $F\colon X\to G$ from Step~2, the composite map $f\circ F\colon X\to\R^r$ need not be continuous because $F$ jumps when a cut point $t_c(z)$ crosses a multiple of $1/N$. To recover continuity, we use barycentric subdivision. 

For a finite simplicial complex $L$ realized in $\R^V$, the \emph{barycenter} of a nonempty simplex $\sigma=\{a_0,\dots,a_d\}\in L$ is $\hat{\sigma}=\frac{1}{d+1}\sum_{j=0}^d a_j\in|\sigma|$, and the \emph{first barycentric subdivision} $L^{(1)}$ is the simplicial complex on vertex set $\{\hat{\sigma} : \emptyset\neq\sigma\in L\}$ whose simplices are the chains $\{\hat{\sigma}_0,\dots,\hat{\sigma}_p\}$ with $\emptyset\neq\sigma_0\subsetneq\dots\subsetneq\sigma_p$ in $L$. Let $K^{(0)}=K$ and $K^{(n)}=(K^{(n-1)})^{(1)}$ for $n\ge 1$. Then $|K^{(n)}|=X$, every simplex of $K^{(n)}$ is contained in $|\sigma|$ for some $\sigma\in K$, and its \emph{mesh} $\max_{\tau\in K^{(n)}}\max_{z,z'\in|\tau|}\|z-z'\|$ tends to $0$ as $n\to\infty$.

We define $\psi_f^{(n)}\colon X\to\R^r$ to be the unique continuous map that agrees with $f\circ F$ on the vertices of $K^{(n)}$ and is affine on each simplex of $K^{(n)}$.

\begin{lemma}\label{lem:interp}
There exists $n\ge 0$ such that $\psi_f^{(n)}\colon X\to\R^r$ satisfies
\[
  \|\psi_f^{(n)}(z)-f(F(z))\| < \frac{\eta}{3}\qquad(z\in X).
\]
\end{lemma}

\begin{proof}
Because $X$ is compact and the functions $t_c\colon X\to[0,1]$ ($c=1,\dots,2m-1$) are continuous, they are uniformly continuous. Since the mesh of $K^{(n)}$ tends to $0$ as $n\to\infty$, we may choose $n\ge 0$ sufficiently large so that for every simplex $\tau\in K^{(n)}$ and any two points $z,z'\in|\tau|$, we have $|t_c(z)-t_c(z')|<1/N$ for all $c\in\{0,\dots,2m-1\}$.

For $t\in[0,1]$, define $\Gamma(t)=\sum_{1\le i\le tN} v_i$. Then for any $y\in X$ and $c\in\{1,\dots,2m-1\}$,
\[
  \Gamma(t_c(y))-\Gamma(t_{c-1}(y)) = \sum_{t_{c-1}(y)N < i \le t_c(y)N} v_i.
\]
Let $\sigma\in K$ and $y\in|\sigma|$. Since $\sigma$ has at most one cell in each column, we have
$t_c(y)-t_{c-1}(y)=y_{(k,\ell),c}$ for every $((k,\ell),c)\in\sigma$. This is $0$ if
$((k,\ell),c)\notin\sigma_y$, so
\[
  F(y) = \sum_{((k,\ell),c)\in\sigma} k\bigl(\Gamma(t_c(y))-\Gamma(t_{c-1}(y))\bigr).
\]

Now fix $z\in X$ and choose a simplex $\tau\in K^{(n)}$ with $z\in|\tau|$. Since $K^{(n)}$ subdivides $K$, $|\tau|\subseteq|\sigma|$ for some simplex $\sigma\in K$. For every vertex $w$ of $\tau$, both $z$ and $w$ lie in $|\sigma|$, so subtracting the two formulas gives
\[
  F(z)-F(w) = \sum_{((k,\ell),c)\in\sigma} k\Bigl(\bigl(\Gamma(t_c(z))-\Gamma(t_c(w))\bigr)-\bigl(\Gamma(t_{c-1}(z))-\Gamma(t_{c-1}(w))\bigr)\Bigr).
\]
Since $|t_c(z)-t_c(w)|<1/N$ for all $c\in\{0,\dots,2m-1\}$, each difference $\Gamma(t_c(z))-\Gamma(t_c(w))$ is $0$ or $\pm v_i$ for a single $i$. Since $\sigma$ has at most $qR$ vertices, the sum has at most $qR$ terms, and since $k\le q-1$, each term is a sum of at most $2(q-1)$ elements from $\{\pm v_1,\dots,\pm v_N\}$. Hence $F(z)-F(w)$ is a sum of at most $2q(q-1)R\le 4q^2R$ elements from $\{\pm v_1,\dots,\pm v_N\}$, so $F(z)-F(w)\in U$ by condition~\textup{(i)} of Theorem~\ref{thm:discrete}. By Lemma~\ref{lem:sep}, we have $\|f(x+u)-f(x)\|<\eta/3$ for all $x\in G$ and $u\in U$, and therefore $\|f(F(w))-f(F(z))\|<\eta/3$. Because $\psi_f^{(n)}(z)$ is a convex combination of the values $f(F(w))$ over the vertices $w$ of $\tau$, the convexity of the Euclidean ball gives $\|\psi_f^{(n)}(z)-f(F(z))\|<\eta/3$.
\end{proof}

\subsection*{Step 4: The $\Z/q$-action on $X$}

Throughout the remainder of the proof, we regard the index $k\in\{0,\dots,q-1\}$ modulo $q$. Define a permutation $T$ of the vertex set $V=(\{0,\dots,q-1\}\times\{1,\dots,R\})\times\{1,\dots,2m-1\}$ by
\[
  T\bigl((k,\ell),c\bigr) = \bigl((k+1,\ell),c\bigr).
\]
Because $T$ permutes the rows while fixing each column, it is a simplicial automorphism of $K$ of order $q$. Hence $T$ extends naturally to a homeomorphism $T\colon X\to X$ of order $q$, given in coordinates by $(Tz)_{(k,\ell),c}=z_{(k-1,\ell),c}$ for all $((k,\ell),c)\in V$, which generates a continuous $\Z/q$-action on $X$.

\begin{lemma}\label{lem:action}
For every $z\in X$,
\[
  F(Tz)-F(z)=h-q\,x_{q-1}(z).\]
\end{lemma}

\begin{proof}
Since $T$ permutes the coordinates within each column, we have $w_c(Tz)=w_c(z)$ and hence $t_c(Tz)=t_c(z)$ for every $c$. Moreover, $\sigma_{Tz}=T(\sigma_z)$, so $S_k(Tz)=S_{k-1}(z)$ and $x_k(Tz)=x_{k-1}(z)$ for every $k$. As $S_0(z),\dots,S_{q-1}(z)$ partition $\{1,\dots,N\}$, we have $\sum_{j=0}^{q-1}x_j(z)=h$, and therefore
\begin{align*}
  F(Tz)-F(z)
  &= \sum_{k=0}^{q-1} k\,x_{k-1}(z) - \sum_{k=0}^{q-1} k\,x_k(z)
   = \sum_{j=0}^{q-2}(j+1)\,x_j(z) - \sum_{j=0}^{q-1} j\,x_j(z) \\
  &= \sum_{j=0}^{q-1} x_j(z) - q\,x_{q-1}(z)
   = h - q\,x_{q-1}(z).\qedhere
\end{align*}
\end{proof}

We can now prove Theorem~\ref{thm:discrete}.

\begin{proof}[Proof of Theorem~\ref{thm:discrete}]
Choose $n\ge 0$ as in Lemma~\ref{lem:interp}, and write $\psi_f=\psi_f^{(n)}\colon X\to\R^r$. Define $\psi\colon X\to\R^R$ as $(b_0,\psi_f)$, where $b_0$ is the function in Lemma~\ref{lem:partition}. Since $\psi$ is continuous and $X$ is $(qR-2)$-connected by Theorem~\ref{thm:chess}, where $R(q-1)-1\leq qR-2$, there exists $z\in X$ such that $\psi$ is constant on its $T$-orbit by Lemma~\ref{lem:coincidence}.

Consider the first coordinate of $\psi$. Since \[b_k(Tz)=\sum_{\ell,c}(Tz)_{(k,\ell),c}=\sum_{\ell,c}z_{(k-1,\ell),c}=b_{k-1}(z), \] we have \[b_0(z)=b_0(Tz)=b_{q-1}(z)=\cdots=b_0(T^{q-1}z)=b_1(z).\] Therefore, we obtain $b_k(z)=1/q$ for every $k$. In particular, $b_{q-1}(z)=1/q$, which together with Lemma~\ref{lem:partition}\textup{(c)} gives \[\bigl||S_{q-1}(z)|-N/q\bigr|=\bigl||S_{q-1}(z)|-Nb_{q-1}(z)\bigr|\le R.\]

Since $S_{q-1}(z)$ is a union of at most $R$ blocks of consecutive integers, applying condition~\textup{(ii)} of Theorem~\ref{thm:discrete} to $S_{q-1}(z)$ implies that \[
  u:=q\sum_{i\in S_{q-1}(z)}v_i=q\,x_{q-1}(z)\in U,
\]
and hence $-u\in U$ by symmetry of $U$.

On the one hand, we have \begin{align*}
\|f(F(Tz))-f(F(z))\|&=\|f(F(z)+h-u)-f(F(z))\|&\text{(Lemma~\ref{lem:action})}\\
&> \eta. &\text{(Lemma~\ref{lem:sep})}
\end{align*}
On the other hand, since $\psi_f(Tz)=\psi_f(z)$, we have 
\begin{align*}
  \|f(F(Tz))-f(F(z))\| &\le \|f(F(Tz))-\psi_f(Tz)\| + \|\psi_f(z)-f(F(z))\| \\
  &< \frac{2\eta}{3}, &\text{(Lemma~\ref{lem:interp})}
\end{align*}
a contradiction.
\end{proof}

The following corollary is a continuous version of Theorem~\ref{thm:discrete}.

\begin{corollary}\label{cor:path}
Let $h\in G$. Suppose that for every identity neighbourhood $U$ and every $R\ge1$ there are a prime $q$ and a continuous path $\gamma\colon[0,1]\to G$ from $0$ to $h$ such that $q\sum_{i=1}^\ell(\gamma(t_i)-\gamma(s_i))\in U$ whenever $\ell\le R$ and $[s_1,t_1],\dots,[s_\ell,t_\ell]$ are interior-disjoint intervals of total length at most $2/q$. Then $h\in W(G)$.
\end{corollary}

\begin{proof}
Fix an identity neighbourhood $U$ and an integer $R\ge 1$. We construct a decomposition of $h$ satisfying conditions~\textup{(i)} and~\textup{(ii)} of Theorem~\ref{thm:discrete} for $(U,R)$. Applying the hypothesis to $(U,R)$ gives a prime $q$ and a continuous path $\gamma\colon[0,1]\to G$ from $0$ to $h$. Choose a symmetric identity neighbourhood $V$ such that every sum of at most $4q^2R$ elements of $V$ lies in $U$. By the uniform continuity of $\gamma$, there exists an integer $N\ge qR$ such that $\gamma(t)-\gamma(s)\in V$ whenever $|t-s|< 2/N$. Let $v_i=\gamma(i/N)-\gamma((i-1)/N)$ for $i=1,\dots,N$, so that
\[
  h = \sum_{i=1}^N v_i = \Bigl[\gamma\Bigl(\dfrac{1}{N}\Bigr)-\gamma(0)\Bigr] + \Bigl[\gamma\Bigl(\dfrac{2}{N}\Bigr)-\gamma\Bigl(\dfrac{1}{N}\Bigr)\Bigr] + \dots + \Bigl[\gamma(1)-\gamma\Bigl(\dfrac{N-1}{N}\Bigr)\Bigr].
\]
Each $v_i$ lies in $V$, so by the construction of $V$ (and its symmetry), condition~\textup{(i)} of Theorem~\ref{thm:discrete} holds.

For condition~\textup{(ii)}, let $S\subseteq\{1,\dots,N\}$ be a union of at most $R$ intervals of consecutive integers with $\bigl||S|-N/q\bigr|\le R$. Write $S$ as a union of $k\le R$ pairwise disjoint nonempty intervals of consecutive integers. Then
\[
  \sum_{i\in S}v_i=\sum_{i\in S}\Bigl(\gamma\Bigl(\dfrac{i}{N}\Bigr)-\gamma\Bigl(\dfrac{i-1}{N}\Bigr)\Bigr)=\sum_{j=1}^{k}\Bigl(\gamma\Bigl(\dfrac{b_j}{N}\Bigr)-\gamma\Bigl(\dfrac{a_j-1}{N}\Bigr)\Bigr),
\]
where $a_j$ is the first index in the $j$-th interval and $b_j$ is the last index in the $j$-th interval. The total length of the intervals $[(a_j-1)/N,b_j/N]$ is
\[
  \dfrac{|S|}{N}\le \dfrac{1}{q}+\dfrac{R}{N}\le \dfrac{2}{q}.
\]
Thus we have
\[
  q\sum_{i\in S}v_i = q\sum_{j=1}^{k}\Bigl(\gamma\Bigl(\dfrac{b_j}{N}\Bigr)-\gamma\Bigl(\dfrac{a_j-1}{N}\Bigr)\Bigr)\in U.\qedhere
\]
\end{proof}

\section{Applications of the decomposition criterion}\label{sec:applications}

We now apply Theorem~\ref{thm:discrete} and its path version, Corollary~\ref{cor:path}, to groups of bounded exponent, topological vector spaces, and groups of step functions $L_0(\phi,A)$.

\subsection{Bounded exponent}

\begin{theorem}\label{thm:bounded}
Let $G$ be a Hausdorff abelian group with $eG=0$ for some $e\ge1$. The following are equivalent:
\begin{enumerate}[\textup{(}a\textup{)}]
  \item $G$ is $\EA$;
  \item $G$ is $\MAP$;
  \item $G$ has no proper open subgroup;
  \item every identity neighbourhood generates $G$.
\end{enumerate}
\end{theorem}

\begin{proof}
(a)$\Rightarrow$(b) follows from Proposition~\ref{prop:minimal}(d). If $G$ has a proper open subgroup $H$, then $G/H$ is a nontrivial discrete abelian group. So $G/H$ has nontrivial characters, and hence so does $G$. This proves (b)$\Rightarrow$(c). (c)$\Rightarrow$(d) follows from the fact that neighbourhoods generate open subgroups. We prove (d)$\Rightarrow$(a) by induction on $e$. The case $e=1$ is trivial. Let $p$ be a prime dividing $e$ and $m=e/p$.

\emph{Step 1: $mG\subseteq W(G)$.}
Let $h=mx\in mG$. Given an identity neighbourhood $U$ and an integer $R\ge1$, take $q=p$ and choose a symmetric identity neighbourhood $V$ such that every sum of at most $4mp^2R$ elements of $V$ lies in $U$. Since $V$ generates $G$, there is a decomposition $x=\sum_{i=1}^N v_i$ with $v_i\in V$. Then \[h=mx=\sum_{i=1}^N mv_i.\] Any sum of at most $4p^2R$ elements from $\{\pm mv_1,\dots,\pm mv_N\}$ is a sum of at most $4mp^2R$ elements of $V$, so condition~(i) of Theorem~\ref{thm:discrete} holds. Since \[p\sum_{i\in S}mv_i=pm\sum_{i\in S}v_i=e\sum_{i\in S}v_i=0\in U,\]condition~(ii) holds too. Hence $h\in W(G)$.

\emph{Step 2: Induction on the quotient.}
Since $W(G)$ is closed, $\overline{mG}\subseteq W(G)$. The quotient $G'=G/\overline{mG}$ is Hausdorff, satisfies $mG'=0$, and is generated by each of its identity neighbourhoods, so $G'$ is $\EA$ by the induction hypothesis. Given a minimal $G$-flow $Y$, since $\overline{mG}$ acts trivially on $Y$ by Step 1, $Y$ is a minimal $G'$-flow. Hence $Y$ is a one-point set. Thus, $G$ is $\EA$.
\end{proof}

\begin{remark}
By Gabriyelyan \cite{gabriyelyan}, an infinite bounded-exponent abelian group admits a Hausdorff $\MAP$ (and hence, by Theorem~\ref{thm:bounded}, $\EA$) topology if and only if all of its leading Ulm--Kaplansky invariants are infinite.
\end{remark}

\subsection{Topological vector spaces}

\begin{theorem}\label{thm:tvs}
Let $E$ be a Hausdorff real topological vector space and $E'$ its continuous dual. Then $W(E)=\mathbf{n}(E)=\bigcap_{\ell\in E'}\ker\ell$. In particular, the following are equivalent:
\begin{enumerate}[\textup{(}a\textup{)}]
  \item $E$ is $\EA$;
  \item $E$ is $\MAP$;
  \item $E'=\{0\}$.
\end{enumerate}
\end{theorem}

\begin{proof}
\emph{Inclusions $W(E)\subseteq \mathbf{n}(E)\subseteq\bigcap_{\ell\in E'}\ker\ell$.}
The first inclusion holds by Proposition~\ref{prop:minimal}(d). For the second inclusion, if $\ell\in E'$ and $\ell(h)\ne0$, composing $\ell/(2\ell(h))$ with the quotient map $\R\to\T=\R/\Z$ yields a continuous character $\chi\colon E\to\T$ with $\chi(h)=1/2\neq 0$, so $h\notin \mathbf{n}(E)$.

\emph{Inclusion $\bigcap_{\ell\in E'}\ker\ell\subseteq W(E)$.}
For nonzero $h\in\bigcap_{\ell\in E'}\ker\ell$, let $U$ and $R\ge1$ be given. Choose a balanced open neighbourhood $B$ of $0$ such that every sum of at most $4R$ elements of $B$ lies in $U$. The convex hull $C=\conv B$ is an open, convex and balanced neighbourhood of $0$, so its Minkowski functional $P(x)=\inf\{t>0: x\in tC\}$ is a continuous seminorm on $E$. If $P(h)>0$, define a linear functional $\ell_0$ on $\R h$ by $\ell_0(\alpha h)=\alpha P(h)$, which satisfies $\ell_0(\alpha h)\le |\alpha|P(h)=P(\alpha h)$. By the Hahn--Banach theorem, $\ell_0$ extends to a continuous linear functional $\ell\colon E\to\R.$ However, $\ell(h)=P(h)>0$, contradicting $h\in\ker\ell$. Hence $P(h)=0$.

  Since $C$ is balanced and $P(h)=0$, there is some $0<t<1$ such that $h\in tC\subseteq C=\conv B.$ Write $h$ as a convex combination $h=\sum_{j=1}^s\lambda_j v_j$ with $v_j\in B$, $\lambda_j>0$, and $\sum_{j=1}^s\lambda_j=1$. Partition $[0,1]$ into consecutive subintervals $I_1,\dots,I_s$ of lengths $\lambda_1,\dots,\lambda_s$, and let $\gamma\colon[0,1]\to E$ be the polygonal path from $0$ to $h$ moving with constant velocity $v_j$ on each $I_j$. Choose a prime $q$ such that $2/q<\min_j\lambda_j$. Let $[a_1,b_1],\dots,[a_k,b_k]\subseteq[0,1]$ be $k\le R$ interior-disjoint intervals of total length at most $2/q$. Then each interval $[a_i,b_i]$ meets at most two consecutive subintervals $I_j,I_{j+1}$ (taking $I_{s+1}=\emptyset$ and $v_{s+1}=0$). Let $\alpha=|[a_i,b_i]\cap I_j|$ and $\beta=|[a_i,b_i]\cap I_{j+1}|$. Then $0\le\alpha,\beta\le b_i-a_i\le 2/q$, hence $0\le q\alpha,q\beta\le 2$. Since $B$ is balanced,
\begin{align*}
q\bigl(\gamma(b_i)-\gamma(a_i)\bigr)&=q(\alpha v_j+\beta v_{j+1})\\
&=\frac{q\alpha}{2}v_j+\frac{q\alpha}{2}v_j+\frac{q\beta}{2}v_{j+1}+\frac{q\beta}{2}v_{j+1}\in B+B+B+B.
\end{align*}
Hence $q\sum_{i=1}^k(\gamma(b_i)-\gamma(a_i))$ is a sum of at most $4k\le 4R$ elements of $B$, and therefore lies in $U$. By Corollary~\ref{cor:path}, $h\in W(E)$.
\end{proof}

\begin{example}\label{ex:lp}
For $0<p<1$, the space $L^p[0,1]$ has trivial continuous dual by a theorem of Day~\cite{day}; see also~\cite{kpr}. Hence $L^p[0,1]$ is $\EA$ by Theorem~\ref{thm:tvs}. However, $L^p[0,1]$ is not exotic, since $f\mapsto e^{-\|f\|_p^p}$ is a continuous positive-definite function, so its extreme amenability does not follow from the result on exotic groups.
\end{example}

\subsection{Groups of step functions}

In this subsection we apply Theorem~\ref{thm:discrete} directly to give a new proof of Sabok's theorem~\cite{sabok} on the extreme amenability of groups of step functions $L_0(\phi,A)$.

Let $\mathcal B$ be a Boolean algebra with a strictly positive \emph{diffused} submeasure $\phi\colon\mathcal B\to[0,\infty)$, meaning that:
\begin{enumerate}[\textup{(}1\textup{)}]
  \item $\phi(0)=0$, and $\phi(b)>0$ for all $b\in\mathcal B\setminus\{0\}$;
  \item $\phi$ is monotone and subadditive;
  \item (\emph{diffusedness}) for every $\varepsilon>0$, there is a finite partition of $1$ in $\mathcal B$ into pieces of submeasure $<\varepsilon$.
\end{enumerate}
For a Hausdorff abelian group $A$, let $L_0(\phi,A)$ be the group of $\mathcal B$-step functions $\sum g_j\one_{b_j}$, where $g_j\in A$ and $\{b_j\}$ is a finite partition of $1$ in $\mathcal B$. The topology on $L_0(\phi,A)$ is given by the neighbourhoods
\[
  \mathcal U(\varepsilon,V)=\Bigl\{\sum g_j\one_{b_j}:\ \phi\Bigl(\bigvee_{g_j\notin V}b_j\Bigr)<\varepsilon\Bigr\}
\]
for $\varepsilon>0$ and $V$ ranging over identity neighbourhoods of $A$. Strict positivity of $\phi$ ensures that $L_0(\phi,A)$ is Hausdorff (for a general diffused submeasure, one first quotients $\mathcal B$ by the null ideal $\{b\in\mathcal B:\phi(b)=0\}$).

\begin{theorem}[Sabok {\cite{sabok}}]\label{thm:sabok}
$L_0(\phi,A)$ is extremely amenable.
\end{theorem}

\begin{proof}
Since the step functions $g\one_b$ ($g\in A$, $b\in\mathcal B$) generate $L_0(\phi,A)$, it suffices to show $g\one_b\in W(L_0(\phi,A))$.

For every identity neighbourhood $U$ in $L_0(\phi,A)$ and every integer $R\ge1$, we find a prime number $q$ and a decomposition of $g\one_b$ which satisfies conditions~\textup{(i)} and~\textup{(ii)} of Theorem~\ref{thm:discrete}.

 Choose $\varepsilon>0$ and an identity neighbourhood $V$ in $A$
such that $\mathcal U(\varepsilon,V)\subseteq U$. Since $\phi$ is diffused, intersecting a finite partition of $1$ with $b$ gives a partition $b=e_1\sqcup\dots\sqcup e_M$ in $\mathcal B$ such that $\phi(e_k)<\varepsilon/(2R)$ for every $k$. Choose a prime $q>2M$. By diffusedness again, we partition each $e_k$ into $m_k$ pieces in $\mathcal B$ of submeasure $<\varepsilon/(4q^2R)$, where $m_k$ are positive integers. Let $L=\max\{2R,m_1,\dots,m_M\}$. Padding each partition with $0$'s to length $L$ and concatenating them in order, we obtain a partition \[
  b = \underbrace{d_1\sqcup\dots\sqcup d_L}_{e_1} \sqcup \underbrace{d_{L+1}\sqcup\dots\sqcup d_{2L}}_{e_2} \sqcup \dots \sqcup \underbrace{d_{(M-1)L+1}\sqcup\dots\sqcup d_{ML}}_{e_M}
\]
of length $N=ML$ such that $\phi(d_i)<\varepsilon/(4q^2R)$ for every $i$. Let $v_i=g\one_{d_i}$ ($1\le i\le N$). Then $g\one_b=\sum_{i=1}^N v_i$.

Since every $\pm v_i$ vanishes outside $d_i$, for any choice of indices $i_1,\dots,i_t\in\{1,\dots,N\}$ with $t\le 4q^2R$, the sum $\sum_{r=1}^t (\pm v_{i_r})$ vanishes outside $\bigvee_{r=1}^t d_{i_r}$, and by subadditivity of $\phi$,
\[
  \phi\Bigl(\bigvee_{r=1}^t d_{i_r}\Bigr) \le \sum_{r=1}^t \phi(d_{i_r}) < 4q^2R\cdot\frac{\varepsilon}{4q^2R} = \varepsilon.
\]
Hence $\sum_{r=1}^t (\pm v_{i_r})\in\mathcal U(\varepsilon,V)\subseteq U$ (as $0\in V$), establishing condition~\textup{(i)}.

For condition~\textup{(ii)}, let $S\subseteq\{1,\dots,N\}$ be a union of at most $R$ intervals of consecutive integers with $\bigl||S|-N/q\bigr|\le R$. Since $q>2M$ and $L\ge 2R$,
\[
  |S|\le \frac{N}{q}+R = \frac{M}{q}L + R < \frac{L}{2} + \frac{L}{2} = L.
\]
Hence each interval in $S$ has fewer than $L$ elements and therefore meets at most two consecutive $L$-blocks $\{(k-1)L+1,\dots,kL\}$. Consequently, $\bigsqcup_{i\in S}d_i$ is contained in the join of at most $2R$ pieces $e_k$, so its submeasure is $<2R\cdot\varepsilon/(2R)=\varepsilon$. As the pieces $d_i$ are pairwise disjoint,
\[
  q\sum_{i\in S}v_i = (qg)\one_{\bigsqcup_{i\in S}d_i}\in \mathcal U(\varepsilon,V)\subseteq U.
\]
Theorem~\ref{thm:discrete} therefore gives $g\one_b\in W(L_0(\phi,A))$.
\end{proof}

\section*{Declaration of generative AI and AI-assisted technologies in the manuscript preparation process}
During the preparation of this work the author used Kimi K3.1 Pro (Moonshot AI) in order to assist with exploring proof ideas, verifying arguments, and improving the readability and language of the manuscript. After using this tool/service, the author reviewed and edited the content as needed and takes full responsibility for the content of this manuscript.

\bigskip
\noindent
Jiangsu Second Normal University \\
Email: \href{mailto:gzhang1993@outlook.com}{gzhang1993@outlook.com}
\end{document}